\documentclass[11pt]{article}
\usepackage[T1]{fontenc}
\usepackage{lmodern}
\usepackage[a4paper,margin=27mm]{geometry}
\usepackage{amsmath,amssymb,amsthm,mathtools,color}
\usepackage{microtype}
\usepackage{authblk}
\usepackage[hidelinks]{hyperref}
\usepackage{bookmark}
\newtheorem{theorem}{Theorem}[section]
\newtheorem{lemma}[theorem]{Lemma}
\newtheorem{claim}{Claim}[section]

\usepackage{enumitem}
\setlist[enumerate]{topsep=3pt,itemsep=2pt,parsep=0pt,partopsep=0pt}
\newcommand{\F}{\mathcal F}
\newcommand{\U}{\mathcal U}
\newcommand{\ip}[2]{\langle #1,#2\rangle}

\begin{document}
	\title{\bfseries Maximum diversity of intersecting families
		\thanks{Leilei Zhang's work was supported by the National Natural Science Foundation of China (Grant Nos.~12601664 and 12571365), JSPS KAKENHI (Grant No.~25KF0036), the Hubei Provincial Natural Science Foundation of China (Grant No.~2025AFB309), the China Postdoctoral Science Foundation (Grant No.~2025M773113), and the Fundamental Research Funds for the Central Universities, Central China Normal University (Grant No.~CCNU24XJ026).}}
	
	%\author[1]{\bfseries Kun Cheng\thanks{Email: chengkunmath@163.com}}
	%\author[2]{\bfseries Jiabao Yang\thanks{Email: jbyang1215@nju.edu.cn}}
	\author[1]{\bfseries Leilei Zhang\thanks{Email: leilei-zhang-gt@outlook.com}}
	
	% \affil[1]{\small Department of Mathematics, East China Normal University, Shanghai, China}
	%\affil[2]{\small School of Mathematics, Nanjing University, Nanjing , P.R. China}
	%\affil[2]{\small School of Mathematics and Statistics, and Key Laboratory of Nonlinear Analysis and Applications (Ministry of Education), Central China Normal University, Wuhan 430079, China}
	\affil[1]{\small Faculty of Environment and Information Sciences, Yokohama National University, Yokohama, Japan}
	\date{}
	\maketitle
	\vspace{-2.71828em}
	
	\begin{abstract}
		A family of $k$-subsets of $[n]$ is intersecting if any two of its  members have a nonempty intersection. Its diversity is the minimum number of members that must be deleted so that all remaining members contain a common point. Katona asked how large the diversity of an intersecting family can be. Lemons and Palmer proved that $\gamma(\mathcal F)\le\binom{n-3}{k-2}$ whenever $n\ge6k^3$. The sufficient condition was subsequently improved to $n\ge6k^2$ by Frankl, to $n>Ck$  by Kupavskii, to $n>72k$ by Frankl, and then to $n>36k$ and $n>10k$ by Frankl and Wang.  These results raise a natural question about the optimal threshold for $n$. Frankl conjectured that the same bound holds whenever $n>3k$. Huang~\cite{Huang} gave counterexamples.  Later, Frankl and Wang~\cite{FW} conjectured that $n>4k$ suffices.  For $n\ge6000$, we prove their conjecture and show that the same bound holds at $n=4k$. We also characterize all families attaining equality.
		
	\end{abstract}
	\noindent\textit{Keywords:} intersecting hypergraphs, diversity, double-diversity, Fano plane\\
	\textit{2020 Mathematics Subject Classification:} 05D05, 05C65.
	
	\section{Introduction}
	For a positive integer $n$, let $[n]=\{1,\ldots,n\}$, and let $\binom{[n]}r$ denote the family of all $r$-element subsets of $[n]$. A family $\mathcal H\subseteq\binom{[n]}r$ is \emph{intersecting} if $H\cap H'\ne\varnothing$ for all $H,H'\in\mathcal H$. The Erd\H{o}s--Ko--Rado theorem is one of the basic results in extremal set theory. It determines the maximum size of a uniform family in which every two members intersect.
	
	\begin{theorem}[Erd\H{o}s--Ko--Rado~\cite{EKR}]
		Let $n\ge2k>0$ be integers, and let $\F\subseteq\binom{[n]}k$ be intersecting. Then
		\[
		|\F|\le\binom{n-1}{k-1}.
		\]
	\end{theorem}
	
	A family is a \emph{star} if its members have a common point. The star consisting of all $k$-sets through a fixed point attains the Erd\H{o}s--Ko--Rado bound. The \emph{diversity} of $\F$ is the minimum number of members whose deletion leaves a star. Equivalently,
	\[
	\gamma(\F)=|\F|-\Delta(\F),
	\]
	where $\Delta(\F)$ is the maximum number of members containing a point. Hilton and Milner~\cite{HM} determined the maximum size of an intersecting family of positive diversity for $n>2k\ge4$. Katona asked how large the diversity itself can be~\cite{LP}. This problem was solved by Lemons and Palmer.
	
	\begin{theorem}[Lemons and Palmer~\cite{LP}]
		Let $k\ge2$ and $n\ge6k^3$ be integers. If
		$\mathcal F\subseteq\binom{[n]}k$ is intersecting, then
		\[
		\gamma(\mathcal F)\le\binom{n-3}{k-2}.
		\]
	\end{theorem}
	
	Magnan, Palmer, and Wood~\cite{MPW} later studied a weighted generalization of diversity. Let  $D=\binom{n-3}{k-2}$.  A construction on three points gives the candidate for the maximum. Let $n\ge2k\ge4$, fix a three-point set $X\subseteq[n]$, and let
	\[
	\mathcal T_{=2}(X)=\{F\in\tbinom{[n]}k:|F\cap X|=2\},
	\qquad
	\mathcal T_{\ge2}(X)=\{F\in\tbinom{[n]}k:|F\cap X|\ge2\}.
	\]
	Every family $\F$ with $\mathcal T_{=2}(X)\subseteq\F\subseteq\mathcal T_{\ge2}(X)$ is intersecting. The family $\mathcal T_{=2}(X)$ has $3D$ members, of which $2D$ contain each point of $X$. A point outside $X$ belongs to at most $3\binom{n-4}{k-3}<2D$ members, with the binomial coefficient taken as zero if $k=2$. Adding any member of $\mathcal T_{\ge2}(X)\setminus\mathcal T_{=2}(X)$ increases both the size and the maximum degree by one, since it contains all three points of $X$. Thus every family between $\mathcal T_{=2}(X)$ and $\mathcal T_{\ge2}(X)$ has diversity $D$.
	
	A series of subsequent works substantially weakened the hypothesis of Lemons and Palmer's theorem, reducing the sufficient condition from $n\ge6k^3$ to $n>10k$. The latter bound is due to Frankl and Wang~\cite[Theorem~1.4]{Ten}.
	
	\begin{theorem}\label{thm-1}
		Let $n\ge k\ge2$ be integers, and let $\F\subseteq\binom{[n]}k$ be intersecting. Then
		$
		\gamma(\F)\le\binom{n-3}{k-2}
		$
		whenever one of the following conditions holds.
		\begin{enumerate}
			\item $n\ge6k^2$, by Frankl~\cite{FranklDiam}.
			\item $n>Ck$ for some absolute constant $C>0$, by Kupavskii~\cite{Kup}.
			\item $n>72k$, by Frankl~\cite{FranklJCTB}.
			\item $n>36k$, by Frankl and Wang~\cite{FW36}.
			\item $n>10k$, by Frankl and Wang~\cite{Ten}.
		\end{enumerate}
	\end{theorem}
	
	Frankl \cite{FranklDiam} had conjectured that $n>3k$ suffices, but this was disproved by Huang \cite{Huang}, Kupavskii \cite{Kup} and Wagner~\cite{Wagner} independently found an isomorphic six-point construction by integer programming.
  Frankl and Wang~\cite{FW} subsequently conjectured that $n>4k$ suffices. For $n\ge6000$, we prove the bound down to the endpoint $n=4k$ and characterize all families attaining equality.
	
	\begin{theorem}\label{main}
		Let $n$ and $k$ be integers with $k\ge2$, $n\ge4k$, and $n\ge6000$.
		If $\F\subseteq\binom{[n]}k$ is intersecting, then
		\[
		\gamma(\F)\le\binom{n-3}{k-2}.
		\]
		Equality holds if and only if there exists a three-element set
		$X\subseteq[n]$ such that
		$
		\mathcal T_{=2}(X)\subseteq\F\subseteq\mathcal T_{\ge2}(X).
		$
	\end{theorem}
	
	We next consider the \emph{double-diversity} of $\F$. For $P\subseteq[n]$, write $\F(\overline P)=\{F\in\F:F\cap P=\varnothing\}$ and abbreviate $\F(\overline{\{i\}})$ to $\F(\bar i)$. The \emph{double-diversity} of $\F$ is
	\[
	\gamma_2(\F)=\min_{P\in\binom{[n]}2}|\F(\overline P)|.
	\]
	It is the minimum number of members whose deletion leaves a family that can be covered by two points. The equality families in Theorem~\ref{main} have double-diversity zero because any two points of $X$ together meet every member.
	
	For $k\ge3$ and $n\ge\max\{k,7\}$, let $\mathcal F_{\mathrm{Fano}}$ consist of all $k$-sets containing a line of a fixed Fano plane on seven points of $[n]$. Frankl and Wang~\cite[Example~1.5]{FWdouble} showed that
	\[
	\gamma_2(\mathcal F_{\mathrm{Fano}})
	=2\binom{n-5}{k-3}-\binom{n-7}{k-5},
	\]
	where a binomial coefficient with a negative lower index is taken to be zero.
	
	Frankl and Wang~\cite{FWdouble} proved that this family maximizes double-diversity when $n\ge13k^2$. They asked whether the same holds for $n\ge Ck$ for some absolute constant $C$. We show that $C=500$ suffices.
	
	\begin{theorem}\label{dd:main}
		Let $k\ge3$ and $n\ge500k$. The maximum double-diversity of an intersecting family in $\binom{[n]}k$ is
		\[
		2\binom{n-5}{k-3}-\binom{n-7}{k-5}.
		\]
	\end{theorem}
	
	To prove Theorem~\ref{main}, we use the Kruskal--Katona theorem to obtain a lower bound on the diversity of each upper shadow of $\F$. We then use spectral estimates to compare the growth of the shadows with the growth of the sections that avoid individual points. If no shadow is contained in $\mathcal T_{\ge2}(X)$ for any three-point set $X$, these estimates force growth incompatible with the Erd\H{o}s--Ko--Rado bound at layer $\lfloor n/2\rfloor$.
	
	For Theorem~\ref{dd:main}, we select sets of at most three points from large subfamilies and show that the selected sets form an intersecting family. When the double-diversity is at least the claimed maximum, every pair is disjoint from at least two selected three-element sets. A classification of Frankl and Wang~\cite[Lemma~3.2]{FWdouble} then reduces the proof to the Fano plane and a six-point family.

	\section{The diversity bound}\label{sec:proof}
	\subsection{Lemmas}
	For a family $\mathcal A$ and a subset $P$ of its ground set, write $\mathcal A(P)=\{A\setminus P:A\in\mathcal A,\ P\subseteq A\}$. We use $\mathcal A(\overline Q)$ for the members avoiding $Q$. For disjoint $P,Q$, let $\mathcal A(P,\overline Q)$ be the link at $P$ in $\mathcal A(\overline Q)$. For $P\subseteq Q$, we use the exact section
	\[
	\mathcal A(P,Q)=\{A\setminus Q:A\in\mathcal A,\ A\cap Q=P\}.
	\]
	In point sections we abbreviate $\mathcal A(\{i\})$, $\mathcal A(\overline{\{i\}})$ and $\mathcal A(\{i\},\overline{\{j\}})$ to $\mathcal A(i)$, $\mathcal A(\bar i)$ and $\mathcal A(i,\bar j)$, respectively, as in Frankl and Wang~\cite{FW,FWdouble}.
	
	We use the following cross-intersection bound in both main proofs. Here \emph{cross-intersecting} means that every member of the first family meets every member of the second.
	\begin{lemma}[Frankl and Wang~{\cite[Lemma~2.4]{FW}}]\label{lex}
		Let $m\ge a+b$, $a\ge1$, and $1\le r<b$. Suppose that $\mathcal A\subseteq\binom{[m]}a$ and $\mathcal B\subseteq\binom{[m]}b$ are cross-intersecting. If $\binom ma-|\mathcal A|=e\le\binom{m-r}a$, then
		$|\mathcal B|\le e\,\frac{\binom{m-r}{b-r}}{\binom{m-r}a}.$
	\end{lemma}

	For a real number $a$ and a nonnegative integer $j$, write $(a)_j=a(a-1)\cdots(a-j+1)$, with $(a)_0=1$. Put
	\[
	E_\eta(p,b)=\frac{(1-p-\eta)(1-p-2\eta)}{p^2}b^2+
	(1-\eta/p)\frac{3-p-4\eta}{1-p}b(1-b).
	\]
	For $s\ge0$ and $H>0$, let $j=\lfloor s/H\rfloor$ and $\Psi(s,H)=jH^2+(s-jH)^2$. Let $\Psi(s,0)=0$.
	
	\begin{lemma}\label{lem1}
		Let $\mathcal A\subseteq 2^{[m]}$ be an intersecting family closed under taking supersets, where $m\ge5999$. Let $\beta$ and $\beta'$ be its densities at layers $t$ and $t+1$, with $\beta>0$. Put $p=t/m$, $\eta=1/m$, and $s=m(\beta'-\beta)$. For each $i$, let $\beta(i)$ and $\beta(\bar i)$ be the proportions of the $t$-sets containing and avoiding $i$, respectively, that belong to $\mathcal A$. Set $h_i=\beta(i)-\beta(\bar i)$ and use the analogous section notation at layer $t+1$.
		
		If $1/4-\eta\le p\le1/2$, $\beta'\le p+\eta$, and $h_i\le H$ for every $i$, where $H\ge0$, then, with $\sigma=\sqrt{(1-\eta)(1-2\eta)(1-3\eta)}$,
		\[
		E_\eta(p,\beta)\le ps+\Psi(\sigma s,\sigma H)+16\eta^2s^2.
		\]
	\end{lemma}
	\begin{proof}
		The function $\Psi(s,H)$ bounds the sum of squares of nonnegative entries at most $H$ with sum at most $s$. If two entries lie strictly between $0$ and $H$, moving mass from the smaller to the larger increases the sum of squares. We continue until at most one entry lies strictly between $0$ and $H$. For $H>0$, $\Psi(s,H)$ is also the minimum of $jH^2+(s-jH)^2$ over integers $j\ge0$. Indeed, consecutive terms differ by $2H[(j+1)H-s]$. Finally, $\Psi(s,H)\le Hs$.
		
		Use the uniform inner product on each layer and the orthogonal basis of Filmus~\cite[Theorem~15]{Filmus}. A level-$j$ basis polynomial is homogeneous of degree $j$. Its squared norm at rank $u$ is proportional to $(u)_j(m-u)_j$, with a factor independent of $u$. For ranks above $m/2$, this follows by complementation, which multiplies the polynomial by $(-1)^j$. Inclusion averaging from rank $u$ to rank $w$ multiplies each degree-$j$ monomial by $(u)_j/(w)_j$. Thus its level-$j$ squared singular value is
		\[
		\frac{(u)_j(m-w)_j}{(w)_j(m-u)_j},
		\]
		with value zero for a level absent in the target. For ranks $t$ and $t+1$ this is $1-j(m-j+1)/[(t+1)(m-t)]$. Disjointness averaging at rank $t$ is inclusion averaging into the complement of the given $t$-set, so its eigenvalue is $(-1)^j(t)_j/(m-t)_j$.
		
		Let $I$ be inclusion averaging from rank $t$ to rank $t+1$ and let $w_j=\|g^{=j}\|^2$ for the level-$j$ projection of the rank-$t$ indicator $g$. Then $w_0=\beta^2$ and $\sum_{j\ge1}w_j=\beta(1-\beta)$.
		
		Let $g'$ be the next indicator and let $r=g'-Ig$. Thus $r\ge0$, $r$ is supported on $g'$, and its mean is $\eta s$. Since $\langle g',Ig\rangle=\beta$, the singular-value identity gives
		\[\sum_j j(m-j+1)w_j=(t+1)(m-t)(\eta s-\|r\|^2).\]
		On nonconstant levels the negative of the disjointness eigenvalue is at most
		\[\frac{(t)_2[j(m-j+1)-(3m-t-4)]+t(m-2)(m-3){\bf1}_{j=1}}{(m-t)_3}.\]
		Equality holds for $j=1,2,3$. Thereafter $j(m-j+1)$ increases and the absolute eigenvalue is at most $(t)_3/(m-t)_3$. The centered point indicators at density $p$ have Gram matrix equal to $p(1-p)/(1-\eta)$ times the projection off the constants. Their inner products with $g$ are $p(1-p)h_i$. Hence $w_1=(1-\eta)p(1-p)\sum_i h_i^2$. Let $W=p-\eta^2/p$. Substituting in the disjointness form, which vanishes on $g$, gives
		\begin{equation} E_\eta(p,\beta)\le W(s-m\|r\|^2)+\sigma^2\sum_i h_i^2. \label{eq:4} \end{equation}
		
		Let $p'=p+\eta$ and $u_i=\beta'(i)-\beta(\bar i)$. Appending $i$ and counting inclusions in its through section gives $u_i\ge\max(0,h_i)$, while $\sum_i u_i=s$. The positive $h_i$ therefore contribute at most $\Psi(s,H)$ to $\sum_i h_i^2$. To control the negative ones let $x_i$ be the point indicator on rank $t+1$. Counting extensions gives
		\[\langle r,x_i\rangle=p'u_i-ph_i .\]
		Indeed $\langle g',x_i\rangle=p'(\beta(\bar i)+u_i)$, and $\langle Ig,x_i\rangle=p\beta(i)+\eta\beta(\bar i)$. Since $r,u_i\ge0$, each negative $h_i$ has magnitude at most $\langle r,x_i\rangle/p$. Applying the same Gram formula at $p'$ to the centered indicator $x_i-p'$ yields
		\[\sigma^2\sum_{h_i<0} h_i^2 \le \sigma^2\eta s^2(p'/p)^2+K(\|r\|^2-\eta^2s^2),\qquad K=\frac{\sigma^2p'(1-p')}{(1-\eta)p^2}.\]
		Now $K<5<mW=t-1/t$ and $\|r\|^2\ge(\eta s)^2/\beta'\ge(\eta s)^2/p'$ by Cauchy--Schwarz on its support. Thus in \eqref{eq:4} the terms other than $Ws+\sigma^2\Psi(s,H)$ are at most $\eta s^2$ times
		\[\sigma^2(p'/p)^2-W/p'+K\eta(1/p'-1) =\eta\left(-5+6\eta+\frac1p+\frac{\sigma^2}{p^2}\right) <16\eta .\]
		The identity uses $W/p'=1-\eta/p$ and $(p')^2+\eta(1-p')^2/(1-\eta)=p^2/(1-\eta)+\eta$; the bound follows from $p>10/41$ and $\eta\le1/5999$. Finally $W\le p$ and $\sigma^2\Psi(s,H)=\Psi(\sigma s,\sigma H)$.
	\end{proof}

	\subsection{Proof of the diversity theorem}
	\begin{proof}[Proof of Theorem~\ref{main}]
		Suppose that $\gamma(\F)\ge D_k$, where $D_t=\binom{n-3}{t-2}$. For $k\le t\le\lceil n/2\rceil$, let $\U_t$ denote the upper shadow of $\F$ at layer $t$. It consists of all $t$-sets containing a member of $\F$. Let $b_t=|\U_t|/\binom nt$ be its density. We also write $b_t(i)=|\U_t(i)|/\binom{n-1}{t-1}$ and $b_t(\bar i)=|\U_t(\bar i)|/\binom{n-1}t$ for the two point-section densities. Let $d_t=\min_i b_t(\bar i)=\gamma(\U_t)/\binom{n-1}t$. Counting inclusions shows that $b_t$ and each $b_t(\bar i)$ are nondecreasing in $t$.
		
		After deleting a point, the first $D_k$ sets in lexicographic order on the remaining points are the $k$-sets containing a fixed pair. The Kruskal--Katona theorem, applied to the complements, shows that initial segments minimize upper shadows~\cite[Theorem~18]{FK}. Thus $\gamma(\U_t)\ge D_t$ and
		\begin{equation} b_t\ge d_t\ge L_t:=\frac{t(t-1)}{(n-1)(n-2)}.\label{eq:1} \end{equation}
		
		If every member of some $\U_t$ meets a three-point set $X$ at least twice, then the same holds for $\F$. Indeed, a member meeting $X$ at most once can be extended to a $t$-set without adding a point of $X$. For each $i\in X$, the only possible members avoiding $i$ are the $D_k$ sets containing $X\setminus\{i\}$ and avoiding $i$. Since $\gamma(\F)\ge D_k$, all of them belong to $\F$. The count in Section~1 gives equality for every family with $\mathcal T_{=2}(X)\subseteq\F\subseteq\mathcal T_{\ge2}(X)$, so this proves both assertions in this case.
		
		Suppose that no shadow has this structure. Each $\U_t$ is intersecting, so $b_t\le t/n$ for $t\le n/2$ by the Erd\H{o}s--Ko--Rado theorem~\cite{EKR}. Let
		\[s=\lfloor n/4\rfloor,\quad j=\lceil3n/7\rceil,\quad h=\lfloor n/2\rfloor,\quad a=b_s,\quad a_0=93/1000 .\]
		At layer $t$, write $z=t/n$, $q=1-z$, and put $v=1/n$.
		
		Put $T(z)=z^2(3-2z)$ and $b_t(i',\bar i)=|\U_t(i',\bar i)|/\binom{n-2}{t-1}$.
		The next estimate controls the differences between point sections in the induction on the layers.
		\begin{claim}
			If $5\le t<n/2$ and $d_t>z^3(4-3z)+4v$, then for any two distinct points $i,i'$,
			\begin{equation}
				\min\{b_t(i',\bar i),b_t(i,\overline{i'})\}\le T(z).\label{eq:2}
			\end{equation}
		\end{claim}
		\begin{proof}
			Let $E=\gamma(\U_t)-D_t$, $A=\binom{n-6}{t-2}$, $B=\binom{n-6}{t-3}$, and $C=\binom{n-6}{t-4}$. Suppose that $E>2C+B-A$ and that both exclusive sections have size greater than $D_t-A+C$. Apply Frankl and Kupavskii's cross-intersection theorem~\cite[Theorem~3]{FK} on $n-2$ points, with both ranks equal to $t-1$ and both of its parameters equal to $3$. There is a common point avoided by fewer than $C$ members of either section. Together with the original two points, it forms a triple $X$. For $i\in X$, let $D_t-e_i$ and $s_i$ count the members with traces $X\setminus\{i\}$ and $\{i\}$ on $X$, respectively. Let $e$ count the members avoiding $X$. Two of the deficits $e_i$ are less than $A$.
			
			As in the proof of Frankl and Wang's Lemma~3.2~\cite{Ten}, apply Lemma~\ref{lex} with $r=3$ to $\U_t(X\setminus\{i\},X)$ and each of $\U_t(\{i\},X)$ and $\U_t(\varnothing,X)$. This yields
			\[
			e_i+E\le s_j+s_\ell+e\quad(\{i,j,\ell\}=X),\qquad
			s_i\le Ce_i/A,\quad e\le Be_i/A\quad(e_i\le A),
			\]
			where the first inequality counts members avoiding $i$. Using the two deficits below $A$, the remaining deficit is at most $2C+B-E<A$. With $S=\sum_{i\in X}e_i$, summing the first inequalities now gives $3E\le(2C+B-A)S/A$. If $S>0$, then $S<3A$ and $E\ge0$ imply $2C+B-A\ge3AE/S\ge E$, a contradiction. Hence $S=0$, so all $s_i$ and $e$ vanish. This contradicts the assumption that no shadow is contained in a three-point family.
			
			Pascal's identity shows that $D_t+2C+B-A$ counts the $t$-sets on $n-1$ points meeting a fixed four-point set at least three times. The density is
			\[\frac{(t)_3(4n-3t-7)}{(n-1)_4} \le\frac{z^3(4-3z)}{1-10v}\le z^3(4-3z)+4v,\]
			since $(n-1)_4\ge n^4(1-10v)$ and $z^3(4-3z)\le5/16$. Thus the hypothesis of \eqref{eq:2} implies $E>2C+B-A$. Similarly, $D_t-A+C$ counts the $(t-1)$-sets on $n-2$ points meeting a fixed three-point set at least twice. For $p=(t-1)/(n-2)\le z\le1/2$ the density is
			\[
			\frac{(t-1)_2(3n-2t-6)}{(n-2)_3}
			=T(p)-\frac{p(1-p)(1-2p)(3n-8)}{(n-3)(n-4)}
			\le T(p)\le T(z).
			\]
		\end{proof}
		
		To compare the densities across layers, write $x=4z-1$ and put $\varepsilon=\max\{a_0-a,0\}$. We use the following functions of $z$.
		\begin{align*}
			d&=z^2u, & u&=1+\frac{2x(8-3x)}{23-x},\\
			B&=z^2w_L, & w_L&=16a_0+\frac{7x(2-x)}{2(6+x)},\\
			V&=z^2w_H, & w_H&=w_L+\frac{(3x-1)(2-x)}{160}.
		\end{align*}
		Let $U=B-4z\varepsilon$. Then $U(1/4)=\min(a,a_0)$. We have $V(1/3)=B(1/3)$, $V(z)\le B(z)$ for $s/n\le z\le1/3$, and $V(1/2)=1/2+1/8000$. Put $t_0=\lfloor n/3\rfloor$.
		
		When $a<a_0$, we use the bound at layer $h$ to obtain an upper bound on the density at layer $j$.
		\begin{claim}\label{claim:intermediate}
			If $a<a_0$, then $4(a_0-a)<1/9$ and $b_j<U(j/n)$.
		\end{claim}
		
		\begin{proof}
			Assume $a<a_0$. We bound $b_h-b_j$ from below. Let $L=1/16-4v/9$. Since $s\ge(n-3)/4$, we have $16L_s\ge1-(7n-19)/[(n-1)(n-2)]$. Thus $a\ge d_s>L$ by \eqref{eq:1}. Let $c=\sqrt{1/a+8}/6$ and $\delta=1-1/\sqrt3$. For $j\le t\le h$, let $R=t/(n-t)$, $R_s=s/(n-s)$, and $P_{l,i}=(l)_i/(n-l)_i$. Let $K_l$ average over disjoint $l$-sets, $J$ average over $s$-subsets of a $t$-set, and $f,g$ be the indicators at $s,t$ with densities $a,b$. By the inclusion spectrum above, the level-$i$ singular value of $J$ is $\sigma_i=\sqrt{P_{s,i}/P_{t,i}}$. In particular $\sigma_i\le h_0^i$, $h_0=(3R)^{-1/2}$, because each factor of $P_{l,i}/R_l^i$ increases with $l$, where $R_l=l/(n-l)$. Let $aqH_t=\ip{(Jf)^{=1}}{g^{=1}}$.
			
			Let $\tau=R^{-2}$. The source form $1-9K_s$ is nonnegative on the nonconstant levels. Since $Jf$ is supported on $g$ and the target family is intersecting, $\ip{Jf}{(1-\tau K_t)g}=a$. For levels $i\ge2$ we claim that the absolute multiplier in this identity, divided by the square root of the source weight, is at most
			$e=\frac{1+R}{6R^{3/2}}.$
			On level two use the identity $1-P_{l,2}/R_l^2=(n-2l)/[l(n-l-1)]$. Since $s\le n/4$ and $3n/7\le t\le n/2$, it gives $1-9P_{s,2}\ge2v$ and $0\le1-\tau P_{t,2}\le v$. The required ratio is at most $\sqrt{v/2}<1/3\le e$.
			
			For level three use
			\[\frac{R_l^3}{P_{l,3}}= \prod_{m=1}^2\left(1+\frac{m(1-R_l)}{l-m}\right).\]
			For $l=s$ the product is at least $1+8v$, since $1-R_s\ge2/3$. For $l=t$ it is at most $(1+v)(1+2v)\le1+4v$, since $1-R\le1/4$ and $t-2\ge n/4$. Hence $(P_{s,3}^{-1}+9)P_{t,3}\ge (36+216v)R^3/(1+4v)\ge36R^3$. Thus $\sigma_3/\sqrt{1+9P_{s,3}}\le1/(6R^{3/2})$. All target multipliers from level three on have absolute value at most $1+R$, since $P_{t,i}\le R^i$. On levels $i\ge4$ use the source weight $\ge8/9$ and $\sigma_i\le h_0^4$; indeed $h_0^4/\sqrt{8/9} =1/(6R^{3/2}\sqrt{2R})$ and $R\ge3/4$. This proves the claim. The centered squared norms in the source form and the ordinary target norm are $a[1+8a]$ and $b(1-b)$, respectively, using $\ip{f}{K_sf}=0$. Let $u_1,v_1$ be the ordinary level-one squared norms. Remove the constant and first terms from the identity and apply Cauchy--Schwarz on the remaining levels. Use $\sqrt{(C-X)(D-Y)}\le\sqrt{CD}-\sqrt{XY}$ to bound the product of the remaining norms by $\sqrt{a(1+8a)b(1-b)}-\sqrt{(1+9R_s)u_1v_1}$. We have $\sqrt{(1+9R_s)u_1v_1}\ge2aqH_t/h_0$ because $aqH_t\le\sigma_1\sqrt{u_1v_1}$, $\sqrt{1+9R_s}/\sigma_1=\sqrt{R(1/R_s+9)}\ge2/h_0$. Consequently
			\[q(1+\tau R-2e/h_0)H_t\ge 1+(\tau-1)b-e\sqrt{(1/a+8)b(1-b)} .\]
			
			Since $q(1+\tau R-2e/h_0)=\delta/R$, this gives $H_t\ge G(z)$, where
			\[G(z)=\frac{1-c-(8/7)(1-2z)^2}{\delta}.\]
			Indeed, let $y=1-2z$ and $p_*=\delta G(z)$. It suffices to prove
			\[(R-p_*)(1-b)+(1/R-p_*)b \ge c(1+R)\sqrt{b(1-b)/R}.\]
			Here $18/25<c<9/11$ by $1/16-1/12000<L<a\le a_0$, and $0<p_*\le1-c<R$. By the arithmetic--geometric mean inequality it suffices to show $(1-p_*)^2-y^2(1+p_*)^2\ge c^2$, after using $y=(1-R)/(1+R)$. This follows from $(1-p_*)^2\ge c^2+(16c/7)y^2$ and $16c/7\ge(2-c)^2\ge(1+p_*)^2$. In particular $1/3<G(z)<2/3$ on $3/7\le z\le1/2$, since $y\le1/7$ and $21/50<\delta<3/7$.
			
			To sum this estimate, let $h_i(t)=b_t(i)-b_t(\bar i)$. The average of $Jf$ over $t$-sets avoiding $i$ is $b_s(\bar i)$. Hence $\ip{Jf}{{\bf1}_{i\in S}-z}=q[a-b_s(\bar i)]$, and the point Gram matrix in the proof of Lemma~\ref{lem1} gives
			\[aH_t=(1-v)\sum_i [a-b_s(\bar i)]h_i(t).\]
			Now
			\[b_{t+1}(i)-b_t(\bar i)=b_{t+1}-b_t+zh_i(t)+(q-v)h_i(t+1).\]
			The left sides are nonnegative and sum to $n(b_{t+1}-b_t)$. Multiply by $a-b_s(\bar i)$ and sum over $i$. These weights sum to zero and none exceeds $a-d_s$, so
			\[zH_t+(q-v)H_{t+1}\le(1-v)(1-d_s/a)n(b_{t+1}-b_t).\]
			Let $\lambda=1-L/a$. The weight $(q-v)/(1-v)$ at the right endpoint is at least $1/2$ for every $t<h$. As $G$ is increasing, the weighted mean of $G(z),G(z+v)$ is at least their arithmetic mean. For our quadratic $G$ the arithmetic mean differs from the integral mean on $[z,z+v]$ by $16v^2/(21\delta)$. As $(h-j)/n\le1/14$, summing the increments gives
			\begin{equation} \lambda(b_h-b_j)\ge\int_{j/n}^{h/n}G(z)\,dz-v^2.\label{eq:5} \end{equation}
			In particular $\lambda/2>(1/14-3v/2)/3-v^2>1/44$. Hence $a>22L/21>a_0-1/36$, so $4(a_0-a)<1/9$.
			
			Suppose, to the contrary, that $b_j\ge U(j/n)$. The formula for $U$ and the derivative estimate $B'/z>33/8$ in Appendix~\ref{app:slopes} give $U(3/7)=B(3/7)-(12/7)(a_0-a)$ and $U'=B'-4(a_0-a)>(3/7)(33/8)-1/9>8/5$ on $[3/7,j/n]$. Consequently
			\[b_j\ge B(3/7)-(12/7)(a_0-a)+(8/5)(j/n-3/7).\]
			Let $\beta=1/2-B(3/7)$. The value $B(3/7)=(9/49)(16a_0+45/94)$ gives $2/15<\beta<5/36$. The integral over the full interval is
			\[I(a)=\int_{3/7}^{1/2}G(z)\,dz=\frac{1-c-8/1029}{14\delta}.\]
			Apply \eqref{eq:5} using $b_h\le h/n$ and $G<2/3$. The two omitted intervals have lengths at most $v$ and $v/2$. Accounting for the lower bound on $b_j$ and $b_h\le h/n$ gives
			\[I(a)-\lambda[\beta+(12/7)(a_0-a)] \le \big[(2/3-8\lambda/5)+(2/3-\lambda)/2\big]v+v^2 < (1-2\lambda)v ,\]
			since $1/22<\lambda<1/3$.
			
			In fact the reverse strict inequality holds. With $\xi=1/a$, subtract $(1-2\lambda)v+\lambda[\beta+(12/7)(a_0-a)]$ from $I(a)$. The derivative of this difference with respect to $\xi$ is at least
			\[-\frac1{300}+L(\beta-2v)-\frac47a_0^2>0:\]
			indeed $dc/d\xi=1/(72c)$, $1008\delta c>300$, and $\lambda=1-L\xi<1/3$. The sign follows from $\beta>2/15$ and $L>1/16-1/12000$. It therefore suffices to check $a=a_0$. At this endpoint $c<96/133$, $1/\delta>97/41$, $13/40<\lambda<24/73$, and $\beta<34/245$ by the displayed value of $B(3/7)$. Hence
			\[I(a_0)> \frac{97}{574}\left(1-\frac{96}{133}-\frac8{1029}\right) >\frac9{197} >\frac{24}{73}\,\frac{34}{245}+\frac7{120000} \ge\lambda\beta+(1-2\lambda)v .\]
			This contradiction proves $b_j<U(j/n)$.
		\end{proof}
		
		The following lower bounds give a contradiction at layer $j$ if $a<a_0$ and at layer $h$ if $a\ge a_0$.
		\begin{claim}\label{barriers}
			For $s\le t\le h$, we have $d_t\ge d(t/n)-v/12$. For $s\le t\le j$, we have $b_t\ge U(t/n)$. If $a\ge a_0$, then also $b_t\ge V(t/n)$ for $t_0\le t\le h$.
		\end{claim}
		
		The proof of Claim~\ref{barriers} is given in Appendix~\ref{app:layers}. If $a<a_0$, it gives $b_j\ge U(j/n)$, contradicting Claim~\ref{claim:intermediate}. If $a\ge a_0$, we use $b_h\ge V(h/n)$. Appendix~\ref{app:slopes} gives $V'\le(14/3)z\le7/3$ on $[1/3,1/2]$. Since $1/2-h/n\le v/2$,
		\[
		b_h-h/n\ge 1/8000-2v/3>0,
		\]
		contrary to $b_h\le h/n$. This completes the proof.
	\end{proof}
	
	\section{Double-diversity}\label{dd:section}
	
	\subsection{Lemmas}
	
	\begin{lemma}\label{dd:point}
		Let $k\ge6$ and $n\ge500k$, and put $B=\binom{n-4}{k-4}$. Every intersecting family of at least $490B$ members of $\binom{[n]}k$ has a point of degree at least $96B$.
	\end{lemma}
	\begin{proof}
		Suppose that every point has degree less than $96B$, and take a subfamily of size $490B$. Apply left shifts as in~\cite[Section~2]{FWdegree} while they change the family and keep every degree below $96B$. Each shift preserves the size and intersecting property. Each shift that changes the family decreases the sum of the point labels over its members, so the process terminates at a family $\mathcal A$. Call a pair \emph{shift-resistant} if its shift changes $\mathcal A$. Such a shift would raise the degree of its receiving point to at least $96B$. Thus at least $96B$ members of $\mathcal A$ meet each shift-resistant pair.
		
		Suppose that there are $30$ pairwise disjoint shift-resistant pairs, and let $X(F)$ count the pairs met by $F\in\mathcal A$. Using $X(F)\le5+\binom{X(F)}6$ and choosing one point from each of six pairs, we obtain
		\[
		30\cdot96B\le\sum_{F\in\mathcal A}X(F)
		\le5\cdot490B+2^6\binom{30}{6}\binom{n-6}{k-6}
		<(2450+260)B,
		\]
		a contradiction. The last inequality follows from $\binom{30}{6}\le30^6/6!$ and $\binom{n-6}{k-6}\le B/500^2$. Let $U$ be the union of a maximal collection of disjoint shift-resistant pairs. Then $|U|\le58$, and $\mathcal A$ is shifted on $[n]\setminus U$. Let $J$ be the union of $U$ and the first seven points of $[n]\setminus U$, so $|J|\le65$.
		
		Discard each member that contains more than half of some prefix of $[n]\setminus U$ of length at least eight. If such a prefix contains $s$ points of the member, then $s\ge5$ and the prefix has length at most $2s-1$. The number of discarded members is at most
		\[
		\sum_{s=5}^{k}\binom{2s-1}{s}\binom{n-s}{k-s}
		\le \frac{126}{1-4/500}\binom{n-5}{k-5}<B,
		\]
		since successive terms have ratio at most $4/500$. Suppose $F,F'\in\mathcal A$ are remaining members with disjoint traces on $J$, allowing $F=F'$ if its trace on $J$ is empty. The sections $\mathcal A(F\cap U,U)$ and $\mathcal A(F'\cap U,U)$ are shifted and cross-intersecting on $[n]\setminus U$. By Frankl, Lee, Siggers and Tokushige~\cite[Lemma~2.11(i)]{FLST}, some prefix of length $t$ outside $U$ contains at least $t+1$ points of the two tails counted with multiplicity. This contradicts disjointness on $J$ if $t\le7$ and the discard rule if $t\ge8$. The remaining traces on $J$ are therefore nonempty and pairwise intersecting.
		
		At most $\binom{65}{6}\binom{n-6}{k-6}\le 65^6B/(6!\,500^2)<420B$ members contain at least six points of $J$. Since fewer than $B$ members were discarded, some remaining trace has at most five points. These points meet all remaining members. It follows that $|\mathcal A|<(5\cdot96+1)B$, a contradiction.
	\end{proof}
	
	\begin{lemma}\label{dd:triple}
		Let $n\ge2k$ and $k\ge5$. Suppose $\F\subseteq\binom{[n]}k$ is intersecting and $T\in\binom{[n]}3$. If $|\F(T)|\ge4\binom{n-4}{k-4}$, then $|\F(\overline T)|\le\binom{n-7}{k-4}$.
	\end{lemma}
	\begin{proof}
		The families $\F(T)$ and $\F(\overline T)$ are cross-intersecting on $[n]\setminus T$. At most $4\binom{n-4}{k-4}$ of the $(k-3)$-sets on this ground set meet four fixed points. Consequently, $\F(T)$ omits at most $\binom{n-7}{k-3}$ sets. The bound follows from Lemma~\ref{lex} with $r=4$.
	\end{proof}
	
	\subsection{Proof of the double-diversity theorem}
	
	\begin{proof}[Proof of Theorem~\ref{dd:main}]
		
		When $n\ge13k^2$, the result follows from Frankl and Wang~\cite[Theorem~1.6]{FWdouble}. We may therefore assume that $500k\le n<13k^2$, which implies $k\ge39$. Put
		\[
		B=\binom{n-4}{k-4},\qquad B_3=\binom{n-3}{k-3},
		\qquad D=2\binom{n-5}{k-3}-\binom{n-7}{k-5}.
		\]
		Suppose $\gamma_2(\F)\ge D$. Since $\binom{n-5}{k-3}=B_3-2B+\binom{n-5}{k-5}$ and $\binom{n-7}{k-5}\le\binom{n-5}{k-5}$, we have
		\[
		D-B_3\ge B_3-4B\ge496B.
		\]
		The last inequality uses $B_3/B=(n-3)/(k-3)\ge500$.
		
		For each subfamily $\mathcal A\subseteq\F$ with $|\mathcal A|\ge490B$, use Lemma~\ref{dd:point} to choose $i$ with $|\mathcal A(i)|\ge96B$. If possible, choose $j\ne i$ with $|\mathcal A(\{i,j\})|\ge18B$. If a pair has been chosen, extend it to a three-element set $T$ with $|\mathcal A(T)|\ge4B$ whenever possible. Let $\mathcal H$ be the family of all sets at which the procedure can stop, over all choices of $\mathcal A$ and all choices in the procedure. For a singleton in $\mathcal H$, its link in the corresponding $\mathcal A$ has size at least $96B$ and maximum degree at most $18B$. For a pair in $\mathcal H$ the bounds are $18B$ and $4B$, respectively. Each three-element set $T\in\mathcal H$ satisfies $|\F(T)|\ge4B$, so Lemma~\ref{dd:triple} gives $|\F(\overline T)|\le\binom{n-7}{k-4}<B$.
		
		To apply the classification of Frankl and Wang, we first show that the selected sets intersect pairwise.
		\begin{claim}\label{dd:cross}
			The family $\mathcal H$ is intersecting.
		\end{claim}
		\begin{proof}
			Suppose that $S,T\in\mathcal H$ are disjoint, and let $\mathcal A,\mathcal B$ be subfamilies that yield $S,T$, respectively. If one of the sets, say $T$, has size three, then $\mathcal A(S,\overline T)$ has at least $(96-3\cdot18)B$, $(18-3\cdot4)B$, or $(4-3)B$ members according as $|S|=1,2$, or $3$. For $|S|=3$ we use that any four points lie in at most $B$ members. Restoring $S$ in each of these members gives at least $B$ members of $\F(\overline T)$, a contradiction.
			
			Thus $|S|,|T|\le2$. The links $\mathcal A(S,\overline T)$ and $\mathcal B(T,\overline S)$ are cross-intersecting on $[n]\setminus(S\cup T)$. A link at a singleton has at least $60B$ members and maximum degree at most $18B$. A link at a pair has at least $10B$ members and maximum degree at most $4B$. Introduce six new points and extend each member of a link at a pair by each of these points in turn. The resulting families are cross-intersecting, have rank $k-1$, have size at least $60B$, and have maximum relative degree at most $2/5$. Adding a new point to a link in this way preserves the relative degree of each old point and gives each new point relative degree at most $1/6$.
			
			The ground set has size $m\le n+4$. Counting the $(k-4)$-sets on $n+1$ points that avoid five prescribed points gives
			\[
			B\ge\left(1-\frac{5(k-4)}{n+1}\right)\binom{n+1}{k-4}
			\ge\frac{99}{100}\binom{n+1}{k-4}.
			\]
			Hence $60B>58\binom{m-3}{k-4}$, and $2/5<14/29$. This contradicts the cross-intersection bound of Frankl and Wang~\cite[Theorem~1.10]{FWdegree}.
		\end{proof}
		
		We check the remaining hypotheses of the classification by applying the selection procedure to subfamilies that avoid a pair of points.
		\begin{claim}
			Every member of $\mathcal H$ has size three, and every pair of points is disjoint from at least two members of $\mathcal H$.
		\end{claim}
		\begin{proof}
			For any pair $P$, applying the selection procedure to $\F(\overline P)$ gives a member $S$ of $\mathcal H$ disjoint from $P$. By Claim~\ref{dd:cross}, no set of size at most two can belong to $\mathcal H$. Now delete from $\F(\overline P)$ all members containing $S$. This deletes at most $B_3$ members and leaves at least $D-B_3\ge496B$ members. The procedure therefore gives a second member of $\mathcal H$ disjoint from $P$, and it differs from $S$.
		\end{proof}
		
		By Frankl and Wang~\cite[Lemma~3.2 and Remark~3.3]{FWdouble}, $\mathcal H$ is isomorphic to the seven lines of the Fano plane or to the six-point family $\mathcal T_0$ of ten triples. In either case every set that meets all members of $\mathcal H$ contains one of them. Let $V$ be the support of $\mathcal H$, and let $\mathcal M$ consist of all $k$-sets containing a member of $\mathcal H$. For each pair $P\subseteq V$, the counts in \cite[Examples~1.5 and 3.1]{FWdouble} give $|\mathcal M(\overline P)|=D$ in the Fano case and $|\mathcal M(\overline P)|=D-\binom{n-7}{k-4}$ in the six-point case.
		
		Let $E=|\F\setminus\mathcal M|$. Every member outside $\mathcal M$ avoids some member of $\mathcal H$. Since each such avoidance section has size less than $B$ and $|\mathcal H|\le10$, we have $E<10B$. For $L\in\mathcal H$, let $m_L$ count the missing $k$-sets with trace exactly $L$ on $V$. These sets belong to $\mathcal M(\overline P)$ for any pair $P\subseteq V\setminus L$. Since $|\F(\overline P)|\ge D\ge|\mathcal M(\overline P)|$, we have $m_L\le E$.
		
		Put $N=n-|V|$. By excluding $|V|+1\le8$ prescribed points from the extensions of $L$, we obtain $\binom{N-4}{k-3}\ge B_3-8B>10B$. If $S\subseteq V$ contains no member of $\mathcal H$, then some $L\in\mathcal H$ is disjoint from $S$. The exact sections $\F(L,V)$ and $\F(S,V)$ are cross-intersecting. The first omits $m_L$ sets, so Lemma~\ref{lex} with $r=4$ gives
		\[
		|\F(S,V)|\le m_L\frac{\binom{N-4}{k-|S|-4}}{\binom{N-4}{k-3}}
		\le E\,\frac{k-3}{N-k},
		\]
		since the binomial coefficients on $N-4$ points increase through the lower index $k-3$. Summing over at most $2^7$ traces gives $E\le 2^7(k-3)E/(N-k)$. The coefficient is less than one for $n\ge500k$, so $E=0$. Thus $\F\subseteq\mathcal M$ and $\gamma_2(\F)\le D$. The Fano family attains $D$ by the count in the introduction.
	\end{proof}
	
	\appendix
	
	\section{Lower bounds on the integer layers}\label{app:layers}
	We prove Claim~\ref{barriers} by induction on the layer. The bound $4\varepsilon<1/9$ follows from Claim~\ref{claim:intermediate} when $a<a_0$ and from $\varepsilon=0$ otherwise. The curves $d-v/12$ and $U$ give lower bounds on the density of each section avoiding a point and on the full density, respectively. For $a\ge a_0$, we also use $V$ from layer $\lfloor n/3\rfloor$ onwards. We first bound the derivatives of the curves. We then show that the margin in each comparison exceeds the error from passing to the next integer layer.
	
	\subsection{Slopes of the comparison curves}\label{app:slopes}
	Let $L_w=(z^2w)'/z=2w+(1+x)w_x$, where primes denote derivatives with respect to $z$. Let $D_w=(z^2w)''=L_w+(1+x)(L_w)_x$. Each of $u,w_L$ has the form $w=A+bx-Cx^2/(1+kx)$, with $(C,k)=(122/529,-1/23)$ and $(7/9,1/6)$, respectively. Both $L_w$ and $D_w$ are concave, since their second derivatives in $x$ are
	\[(L_w)_{xx}=\frac{-2C(4-3k+kx)}{(1+kx)^4},\qquad (D_w)_{xx}=\frac{-24C(1-k)^2}{(1+kx)^5}.\]
	Let $e=w_H-w_L$. Direct differentiation gives
	\[0\le L_e=(3+15x-12x^2)/160<1/20,\qquad D_e=(18+6x-36x^2)/160<1/8\quad(1/4\le x\le1).\]
	On $[-1/1000,1]$, endpoint values give $L_u>8/3$ and $L_{w_L}>15/4$; on the shorter interval ending at $3/4$ they give $L_{w_L}>33/8$. The tangents at $2/5$ bound $L_u<14/3$ and $L_{w_L}<14/3-1/20$ on the full interval. Similarly, the tangent to $D_u$ at $2/9$ gives $d''<9/2$, and that to $D_{w_L}$ at $0$ gives $B''<49/8$. To bound each tangent above, take the larger of its endpoint values. Thus $L_{w_H}>15/4$, $L_{w_H}<14/3$, and $V''<25/4$. On the interval for $U$ we have $L_{w_L}>33/8$. Since $U'=B'-4\varepsilon$, $4\varepsilon<1/9$ and $U''=B''$, we obtain $d'>13/20$ and $9/10<f'<14z/3$ for $f=U,V$.
	
	\subsection{Margins for the comparison curves}
	We use the identity $lH^2+(S-lH)^2=SH-(S-lH)((l+1)H-S)$ to bound $\Psi(S,H)$ by choosing an integer $l$. For a section avoiding a point, let $H=(T-d)/q$. The scaled difference $q[E_0(z,d)-zd'-\Psi(d',H)]/z^2$ is at least $M_d$, where
	\[qM_d=q\{qu(u+1-4z)-4z(1+2zq-zu)u_x\} +\big(qL_u-5qH/z\big)\big(6qH/z-qL_u\big).\]
	Here we used $\Psi(S,H)\le5H^2+(S-5H)^2$. For a full-family curve $z^2w$, let $H=(z^2w-d)/z=z(w-u)$. Using $\Psi(S,H)\le SH$ gives the scaled difference bounded below by
	\[M(w)=w[2qu+(1+z)(1-w)]-4zq(1+w-u)w_x .\]
	With the packing correction for $l=7$ the lower bound becomes $M_7(w)=M(w)+q[L_w-7(w-u)][8(w-u)-L_w]$.
	
	For a deletion, a common whole-family layer, and a later dense layer, respectively, the required margins are
	\begin{align}
		M_d&>1/195 &&(-3v\le x\le1),\nonumber\\
		M(w_L)&>1/110 &&(-3v\le x\le5/7+4v),\label{eq:6}\\
		M_7(w_H)&>1/110 &&(1/3-3v\le x\le1).\nonumber
	\end{align}
	The bounds with $l=5,7$ are valid without locating $\lfloor S/H\rfloor$.
	
	The three signs follow from the same elementary test. In the order of \eqref{eq:6}, let $P$ be the polynomial obtained by multiplying the difference between the two sides by the respective positive factor
	\[2000q(1-x/23)^4,\quad 2000(1-x/23)(1+x/6)^3,\quad 2000(1-x/23)^2(1+x/6)^4 .\]
	Here derivatives of $P$ are with respect to $x$. We show that each polynomial lies above a positive tangent line. Let $(c,x)$ take the following three values, with $0\le y\le1$.
	\[(4/13,1-2y),\qquad (3/8,y-1/8),\qquad (19/24,y+5/16).\]
	The three ranges contain the intervals in \eqref{eq:6}. In each case $P(c)+P'(c)(x-c)>1/8$ at both endpoints, hence throughout. Let
	\[\frac{P(x)-P(c)-P'(c)(x-c)}{(x-c)^2}=\sum_{i=0}^m r_i y^i,\qquad s_i=r_0+\cdots+r_i .\]
	It suffices to check $s_i>0$ for each $i$. The right-hand side then equals $(1-y)\sum_{i<m}s_i y^i+s_my^m>0$.
	
	The three quotients have degrees $6,5,9$, respectively. In the first quotient only $r_4,r_5,r_6$ are negative, so only $s_0>2/5$ and $s_6>79$ need checking. In both other quotients only $r_2,r_4,r_5$ are negative; the relevant partial sums $s_0,s_2,s_5$ exceed $123,54,312$ and $3,438,1102$, respectively. To check the coefficients, let $x=\alpha+\beta y$ and expand $P(\alpha+\beta y)=\sum b_j y^j$ using its factored formula. Starting with $r_{m+1}=r_{m+2}=0$, two successive divisions by $x-c$ amount to
	\[\beta^2r_j=b_{j+2}-2\beta(\alpha-c)r_{j+1}-(\alpha-c)^2r_{j+2} \qquad(j=m,m-1,\ldots,0).\]
	This proves \eqref{eq:6}.
	
	\smallskip\noindent\emph{Changing the starting density.}
	For $b=B,U$, let $\mathcal M(b)=q[E_0(z,b)-(z+(b-d)/z)b']/z^2$. We use $U/z=B/z-4\varepsilon$, $U'=B'-4\varepsilon$, and $qE_0(z,b)=(3-z)b+(1-3z)b^2/z^2$ to obtain
	\[\mathcal M(U)-\mathcal M(B)=\frac{4\varepsilon}{z}\! \left[q(L_{w_L}-3)-(1-3z)(w_L+u-1)+\frac{2(U-d)}z\right]\ge0 .\]
	Indeed
	\[w_L-u=\frac{61}{125} +\frac{x(130-135x+19x^2)}{2(6+x)(23-x)}>\frac7{15} \qquad(-1/1000\le x\le1):\]
	the coefficient of $x$ is between zero and one. Since $4\varepsilon/z<7/15$, we have $U>d$. On the interval of the $U$ comparison $x\le5/7+4v<3/4$, so $L_{w_L}>33/8$ by the slope bound above. Also $w_L+u-1<13/5$ and is positive, and $(1-3z)_+/q<2/5$, where $y_+=\max\{y,0\}$. The first two terms in brackets therefore have sum at least $q(9/8-26/25)>0$. This proves \eqref{eq:6} for the translated curve.
	
	\subsection{Passing to integer layers}
	We first prove the bound on $d_t$ up to $h$ and the bound using $U$ up to $j$. For $a\ge a_0$, the bound using $V$ starts at $t_0$. In this case $U=B$, $t_0\le j$, and $t_0/n\le1/3$, so $b_{t_0}\ge B(t_0/n)\ge V(t_0/n)$. For $t\ge t_0$, $z\ge1/3-2v/3$ and hence $x\ge1/3-3v$, as required in \eqref{eq:6}. At $s=\lfloor n/4\rfloor$, we have $u\le1$ and $(z^2-L_s)/v= [z(1-3z)+2z^2v]/[(1-v)(1-2v)]<1/12$. Thus \eqref{eq:1} gives the initial bound on $d_s$. Also, $U$ is increasing and $U(1/4)=\min(a,a_0)\le b_s$. At every subsequent step $d_t\ge d-v/12$ guarantees the hypothesis for applying \eqref{eq:2}. Indeed, $u-(4z-3z^2)>1/8$: after clearing denominators this says $23+25x-17x^2-3x^3>0$, by concavity and evaluation at $-1/1000,1$. Since $z\ge(1-3v)/4>1/5$, the gain $z^2/8$ exceeds $4v+v/12$.
	
	Suppose one of these bounds fails for the first time at $t+1$. For a deletion take $i$ minimizing $b_{t+1}(\bar i)$, and use the same point at both ranks: $(\beta,\beta')=(b_t(\bar i),b_{t+1}(\bar i))$ and $m=n-1$. For the whole family use $(\beta,\beta')=(b_t,b_{t+1})$ and $m=n$. Let $\phi$ denote the relevant comparison curve, $d-v/12$, $U$, or $V$. Let $p=t/m$, $\eta=1/m$, $s'=m(\beta'-\beta)$, and $S=m[\phi(z+v)-\phi(z)]$. Then
	\[0\le s'\le S,\qquad \phi\le\beta\le\phi+(S-s')/m .\]
	Taylor's inequality yields
	\begin{equation} S\le(1-v)(d'+9v/4)\quad\text{for a deletion},\qquad S\le f'+25v/8\quad\text{for } f=U,V.\label{eq:7} \end{equation}
	In particular $S<5z$ in all three comparisons.
	
	Here $1/4-\eta<p\le1/2$. By the choice of the minimizing vertex, $\beta'\le b_{t+1}$ for a deletion, with equality for the full layer. Hence $\beta\le\beta'\le(t+1)/n\le\min\{1/2,p+\eta\}$. For a deletion $b_t(\bar i)-b_t(\bar j)=t(b_t(j,\bar i)-b_t(i,\bar j))/(n-1)$ and $h_j=(b_t(j,\bar i)-\beta)/(1-p)$. Since $b_t(\bar j)\ge\phi$ and $b_t(\bar i)=\beta\le\phi+(S-s')/m$, either orientation of \eqref{eq:2} gives $h_j\le H_*+v(S-s')/[z(1-p)]$ with $H_*=(T-\phi)/(1-p)$. For the whole family the same bound follows from $h_j=(\beta-b_t(\bar j))/z$, with $H_*=(\phi-d+v/12)/z$. The function $\Psi(S,H)$ is nondecreasing in each argument. Differentiating its quadratic pieces gives slope bounds $2H$ in $S$ and $2S$ in $H$. Thus increasing $H_*$ as above costs at most $2Sv(S-s')/[z(1-p)]\le p(S-s')$, by $S<5z$. Also $E_\eta(p,b)$ increases for $0\le b\le1/2$. Consequently a first failure requires
	\begin{equation} E_\eta(p,\phi)\le pS+\Psi(\sigma S,\sigma H_*)+16\eta^2 S^2.\label{eq:8} \end{equation}
	We compare this directly with the continuous margins in \eqref{eq:6}.
	
	\smallskip\noindent\emph{The left side of \eqref{eq:8}.}
	Measure errors in units of $z^2/q$. Since $z\ge(1-3v)/4$,
	\[q/z\le 3+12v/(1-3v)<3+13v<49/16,\qquad q/z^2<13 .\]
	Let $e=n-m\in\{0,1\}$ and $\ell=\phi/z^2$. The two coefficients in $E_\eta(p,\phi)$ are
	\[\frac{(q-(e+1)v)(q-(e+2)v)}{z^2}, \qquad (1-v/z)\frac{3-z-(4+3e)v}{q-ev}.\]
	The last fraction is at least $(3-z-4v)/q$ since $2z\ge4v$. Dropping positive quadratic terms in $v$ gives
	\begin{equation} \frac q{z^2}\,[E_0(z,\phi)-E_\eta(p,\phi)] \le v\left[(2e+3)(q\ell)^2+3(1+z)\ell/z\right].\label{eq:9} \end{equation}
	
	A common estimate suffices for both coefficients on the right of \eqref{eq:9}. Let $K=(1+z)\ell/z$. We have
	\[K\le5+13v\quad\text{for a deletion},\qquad K<38/5\quad\text{for either whole-family curve}.\]
	For $x<0$ this follows from $u\le1$, $w_L\le16a_0$, and $(1+z)/z<5+13v$. For $x\ge0$, the deletion bound follows from
	\[5(1+x)-(5+x)u=\frac{2x(6+5x+3x^2)}{23-x}\ge0.\]
	For the other two curves, use $\ell\le3/2+7x(2-x)/[2(6+x)]+1/80$. Multiplication by $(1+z)/z=(5+x)/(1+x)$ bounds the first two terms together by $15/2$: after clearing denominators the difference has numerator $x(2+33x+7x^2)$. The last term contributes at most $1/16$.
	
	Since $64z^2-53z+11>0$, we have $q\ell=Kzq/(1+z)<11K/64$. The cost in \eqref{eq:9} is therefore less than $75v/4$ for a deletion and $29v$ for a whole-family curve, by substitution. For a deletion we must also replace $\phi=d-v/12$ by $d$. Since $qE_0(z,b)=(3-z)b+(1-3z)b^2/z^2$, this costs at most $v[3-z+2\max\{1-3z,0\}u]/(12z^2)<5v$, as $u\le3/2$ and $z>16/65$.
	
	\smallskip\noindent\emph{The right side of \eqref{eq:8}.}
	The arithmetic--geometric mean inequality gives $\sigma\le(1-v)(1-2v)$, so $\sigma^{-1}\ge1+3v$. The scaled remainder in \eqref{eq:8} is at most $400v^2/(1-v)^2<v/12$.
	
	For a deletion take $H=(T-d)/q$. Since $[(1-v)\sigma]^{-1}\ge1+4v$ and $4d'>9/4$, \eqref{eq:7} gives $\sigma S\le d'$. Also $T-d\ge z^2(3/2-2z)>1/24$ (the latter expression increases on $[6/25,1/2]$). Using $q/(1-p)=(1-v)/(1-v/q)$ and $q\ge1/2$ gives
	\[\frac{\sigma H_*}{H}\le(1-v)^2 \left(1+\frac{v}{12(T-d)}\right)\le(1-v)^2(1+2v)\le1.\]
	Thus $\Psi(\sigma S,\sigma H_*)\le\Psi(d',H)$. By \eqref{eq:7}, $pS\le z(d'+9v/4)$, and the total scaled error on the two sides of \eqref{eq:8} is less than $(75/4+5+7)v<1/195$, since $9q/(4z)+1/12<7$.
	
	For either whole-family curve, let $f=\phi$ and $H=(f-d)/z$. Then $H_*=H+v/(12z)$ and $0<H<8z/5$: positivity follows from $U>d$ for $U$ and from $w_L-u>7/15$ and $w_H-w_L\ge-1/80$ for $V$, and $H/z=\ell-u<38/15-14/15$ by the bound on $K$ and $u>14/15$. Since $\sigma^{-1}\ge1+3v$ and $f'>9/10$, \eqref{eq:7} gives $\sigma S\le f'+v/2$. The two slope bounds for $\Psi$ now give
	\[\Psi(\sigma S,\sigma H_*)\le \Psi(f',H)+vH+\frac{(f'+v/2)v}{6z}.\]
	For $U$ use $\Psi(f',H)\le f'H$ as in the continuous bound. Thus the same error estimate applies to $U$ and $V$. Including \eqref{eq:9}, the linear term and the remainder, the total scaled cost is less than
	\[v\left[29+\left(\frac{25}{8}+\frac85\right)\frac{49}{16} +\frac{13}{6}\left(\frac{14}{3}+\frac{1}{100}\right)+\frac1{12}\right] <54v<1/110 ,\]
	where $f'/z<14/3$ and $v/(2z)<1/100$. All first failures contradict \eqref{eq:6}, proving Claim~\ref{barriers}. \hfill$\square$
	
	\section*{Declarations}
	\noindent \textbf{Conflict~of~interest}:
	The authors declare that they have no known competing financial interests or personal relationships that could have appeared to influence the work reported in this paper.
	
	\noindent \textbf{Data~availability}:
	Data sharing is not applicable to this paper as no datasets were generated or analyzed during the current study.

	\noindent \textbf{AI~usage}:
	The author used ChatGPT (OpenAI) to assist with language editing and the refinement of the presentation of the manuscript. The authors carefully reviewed and revised all AI-assisted text and take full responsibility for the content of the manuscript.

\end{document}